\documentclass[11pt,leqno]{amsart}
\usepackage[T1]{fontenc}
\usepackage{amsmath,amssymb,mathpazo,microtype}
\usepackage[letterpaper,hmarginratio=1:1,textwidth=5.95in,textheight=9in,headheight=14pt,headsep=17pt]{geometry}
\usepackage{tikz}
\usetikzlibrary{arrows.meta}
\usepackage[hypertexnames=false,bookmarksnumbered=true,hidelinks]{hyperref}
\hypersetup{pdftitle={Unique continuation for Neumann problems via Weiss-type monotonicity formulas}}
\allowdisplaybreaks[2]
\numberwithin{equation}{section}
\newtheorem{theorem}{Theorem}[section]
\newtheorem{proposition}[theorem]{Proposition}
\newtheorem{corollary}[theorem]{Corollary}
\theoremstyle{remark}

\newcommand{\R}{\mathbb R}
\newcommand{\Om}{\Omega}
\newcommand{\al}{\alpha}
\newcommand{\ep}{\varepsilon}

\newcommand{\p}{\partial}
\newcommand{\Id}{\mathrm{Id}}
\newcommand{\cF}{\mathcal F}
\DeclareMathOperator{\diver}{div}

\newcommand{\Rdp}{\mathbb R^d_+}

\newif\ifcylinderexample
\cylinderexamplefalse

\begin{document}
\title[Unique continuation for the Neumann problem]{Unique continuation for Neumann problems via Weiss-type monotonicity formulas}
\author[Z. Li]{Zongyuan Li}
\address[Z. Li]{Department of Mathematics, City University of Hong Kong, 83 Tat Chee Avenue, Kowloon Tong, Hong Kong SAR}
\email{zongyuan.li@cityu.edu.hk}
\thanks{Z. Li was partially supported by the Hong Kong RGC grant ECS 21307225 and the NSFC grant 12501275.}

\date{}
\subjclass[2020]{35J25, 35A02, 35B40}
\keywords{Neumann problem, doubling inequality, strong unique continuation, monotonicity formula, asymptotic expansion}

\begin{abstract}
We prove the strong unique continuation property for harmonic functions with zero Neumann data on $C^{1,\al}$ domains. The main ingredient is a Weiss-type monotonicity formula obtained by combining two vector fields with different centers. 
\end{abstract}
\maketitle

\section{Introduction}

Let $\Om\subset\R^d$, $d\ge 3$, be a domain with $0\in\p\Om$. In this paper, we study the strong unique continuation property (SUCP) and the asymptotic behavior near $0$ of solutions to the Neumann problem
\begin{equation}\label{eq-problem}
 \begin{cases}
    \Delta u=0 &\text{in }\Om\cap B_1,\\
    \p u/\p n=0 &\text{on }\p\Om\cap B_1 .
 \end{cases}
\end{equation}
Here $n$ is the unit outward normal. Assume $\Om\cap B_1$ is connected. We understand \eqref{eq-problem} in the weak sense, i.e.,
\[
 \int_{\Om\cap B_1}Du\cdot D\varphi=0,\qquad\forall\,\varphi\in C_c^\infty(B_1).
\]
For a non-trivial real-valued solution $u$ of \eqref{eq-problem}, denote
\[
 m_x(r)=\int_{\Om\cap B_r(x)}u^2,\qquad
 N_u(x,r)=\log_2\frac{m_x(r)}{m_x(r/2)},\qquad
 x\in\overline\Om,\quad B_r(x)\subseteq B_1 .
\]
Here $m_x(r)>0$ by interior analyticity and the connectedness of $\Om\cap B_1$. We refer to $N_u(x,r)$ as the doubling index of $u$ at $x$ and scale $r$. We say that $u$ vanishes to infinite order at $x$ if $m_x(r)=O(r^l)$ for every $l>0$.

\begin{theorem}\label{thm}
Let $\Om$ be a $C^{1,\al}$ domain, $0<\al\le1$. Suppose $u\in H^1(\Om\cap B_1)$ is a non-trivial solution of \eqref{eq-problem}. Then
\begin{equation}\label{eq-doubling}
 \sup_{\substack{x\in\overline\Om\cap B_{1/2}\\0<r\le1/2}}N_u(x,r)
 \le C\big(1+N_u(0,1)\big),
\end{equation}
where $C$ depends only on $d$ and $\Om$. In particular, $u$ can vanish only to finite order at each point of $\p\Om\cap B_1$.
\end{theorem}

The last assertion of Theorem~\ref{thm} is usually referred to as the strong unique continuation property (SUCP).

Combining Theorem~\ref{thm} with Proposition~\ref{prop-exp} below, we obtain the following expansion.

\begin{corollary}\label{cor-exp}
Under the assumptions of Theorem~\ref{thm}, fix any point of $\p\Om\cap B_1$. By a rigid motion, take it to be $0$ with $n(0)=-e_d$. There exist an integer $k\ge0$ and a unique nonzero homogeneous harmonic polynomial $P_k$ of degree $k$, even in $x_d$, such that, as $x\to0$ in $\overline\Om$,
\begin{equation}\label{eq-expansion}
 u(x)=P_k(x)+o(|x|^k),\qquad Du(x)=DP_k(x)+o(|x|^{k-1}).
\end{equation}
In particular, $u$ has the same vanishing order from the bulk and from the boundary, and $N_u(0,r)\to d+2k$ as $r\downarrow0$.
\end{corollary}

\subsection{Vanishing order and asymptotic expansion}
Let us first consider the case when $\Om=\Rdp:=\{x_d>0\}$. The even extension of $u$ is harmonic in $B_1$. The first nonzero term in its Taylor expansion gives $P_k$ in \eqref{eq-expansion}. Notice that $P_k(x',0)$ cannot vanish identically, since $D_dP_k(x',0)=0$ and a harmonic polynomial is determined by its Cauchy data on a hyperplane.

For a curved boundary, after flattening and reflection one obtains a divergence form elliptic equation. On $C^{1,1}$ domains, Adolfsson and Escauriaza \cite{AE} proved that $u$ can vanish only to finite order, both from the bulk and from the boundary. They constructed a change of variables so that the reflected coefficients are Lipschitz, which allows one to apply an interior frequency formula as in Garofalo and Lin \cite{GL}. See also Lin \cite{Lin} for the Dirichlet problem, and \cite{LW,Li} for the Robin problem. When the boundary is $C^{1,\al}$, $0<\al<1$, even for the Laplacian one can in general only expect H\"older continuity of the coefficients after such a change of variables and reflection. In two dimensions, Cai, Zhu and Zhuge \cite{CZZ} used the stream function to reduce the Neumann problem to a Dirichlet problem and obtained quantitative estimates on planar $C^{1,\al}$ and convex domains.

There is another way of looking at this question. Assume $n(0)=-e_d$. For $r>0$ small, denote
\[
 u_r(x)=\frac{u(rx)}{(r^{-d}\int_{\Om\cap B_r}u^2)^{1/2}} .
\]
By \cite[Lemma~3.1 and Corollary~3.2]{Li}, if $\Om$ is $C^1$ near $0$, then either $u$ vanishes to infinite order at $0$, or $u_r$ converges, up to a subsequence, to a non-trivial homogeneous harmonic polynomial satisfying the zero Neumann condition on $\p\Rdp$. The convergence is pointwise in $B_1\cap\Rdp$. Moreover, the degree is independent of the subsequence. We refer to this degree as the limiting homogeneity. The question of an expansion for $C^{1,\al}$ domains was raised in \cite[Remark~3.3(b)]{Li}.

Two questions arise naturally. Can we rule out the first alternative? In the second case, denoting the limiting homogeneity by $k$, does $u(rx)/r^k$ converge to a non-trivial polynomial as $r\downarrow0$? Notice that here we have changed the normalization and we do not pass to a subsequence. Knowing the limiting homogeneity alone is insufficient. In fact, for the Dirichlet problem, Kriventsov and Li \cite[Theorem~1.9]{KL} constructed a convex domain in $\R^3$ with a tangent half space at $0$, on which a solution has two different normalized blowups, multiples of $x_1x_3$ and $x_2x_3$, respectively. In this example the Almgren frequency is monotone and its limit is two.

For interior points, Han \cite[Theorems~1.5 and~3.1]{Han} obtained expansions for weak solutions of divergence form equations with Lipschitz coefficients and, at points of finite vanishing order, for strong solutions of nondivergence form equations with H\"older coefficients. At a conical boundary point, Felli and Ferrero \cite{FF} obtained homogeneous asymptotics for a class of Dirichlet problems on perturbations of cones. For Neumann problems on cones, we refer to Dipierro, Felli and Valdinoci \cite{DFV}. In the Dirichlet case on $C^{1,\rm Dini}$ domains, Kenig and Zhao \cite[Theorem~1.1]{KZexp} obtained a unique leading polynomial with estimates on the remainders for both $u$ and $Du$. See \cite[Theorems~1.3 and~1.6]{KL} for the distinction between limiting homogeneity and asymptotic expansion under assumptions at a single point.

Theorem~\ref{thm} answers the first question quantitatively. Indeed, combining {\rm(SUCP)} with the existence of a limiting homogeneity gives a doubling inequality at each point, with a constant depending on $u$ and the point. In \eqref{eq-doubling} the dependence on $u$ is only through a single doubling index. In particular, the vanishing orders at all points of $\p\Om\cap B_{1/2}$ are bounded by $C(1+N_u(0,1))$.

For the second question, suppose $\Om$ is $C^{1,\rm Dini}$ near $0$ and $u$ has finite vanishing order there. After flattening and even reflection, the coefficient matrix may jump across the plane but approaches the identity at $0$ at a Dini rate. See S.~Kim \cite[Proposition~5.7 in the arXiv version]{Kim} for the corresponding polynomial approximation. In this paper, we provide a short alternative proof. See Proposition \ref{prop-exp}.

As for the first question, it would be interesting to know whether {\rm(SUCP)} holds for $C^{1,\rm Dini}$ domains.

\subsection{Ideas of the proofs}\label{subsec-proof-idea}
The key idea in proving {\rm(SUCP)} is to use a Weiss-type functional. We write it as the flux of a vector field. Under the Neumann condition, the tangential energy and the square of the solution enter the boundary flux with opposite signs for positive homogeneity. For this, we take two centers on opposite sides of the tangent plane and modify the corresponding radii so that they agree on the boundary. This makes both contributions to the outward flux nonpositive.

To accomodate errors coming from curved boundaries, we perturb the radius to construct new surfaces of integration in Proposition~\ref{prop-flux}. They are still independent of the homogeneity parameter. Letting this parameter tend to infinity rules out vanishing of infinite order. For the doubling inequality in Theorem~\ref{thm}, we compare the flux with Almgren's frequency at radii where the derivative of the frequency is nonpositive. At these radii the solution is approximately homogeneous, which enables us to handle the two different weights in the flux.

For the expansion, all we need from Theorem~\ref{thm} is the finiteness of the vanishing order. By compactness, the normalized blowups can then be approximated by homogeneous harmonic polynomials of the same degree $k$. After flattening the boundary, we rescale the solution according to this degree and project it onto the spherical harmonics of degree $k$ that are even in the normal variable. We differentiate the projection with respect to the radius. The Dini condition makes this bound integrable, so the projection converges to a nonzero limit. This determines the blowup uniquely.

In Section~\ref{sec-idea}, we introduce the motivation of the choice of the two fields. Section~\ref{sec-mon} is devoted to the proof of Theorem~\ref{thm}. The Weiss-type monotonicity formula can be found in Propostion \ref{prop-flux}. In Section~\ref{sec-limit}, we prove the asymptotic expansion.

\section{Motivation for the monotonicity formula}\label{sec-idea}

\subsection{The Weiss functional, Almgren's frequency, and (SUCP) in the half space}\label{subsec-flat}
Let $B_r^+=B_r\cap\Rdp$, $S_r^+=\p B_r\cap\Rdp$ and $\mu=(d-2)/2$. Suppose $u$ solves \eqref{eq-problem} in the half space. For $l\ge0$ consider
\begin{equation}\label{eq-weiss}
 \mathcal W_l(r)=r^{2-d-2l}\int_{B_r^+}|Du|^2
                   -lr^{1-d-2l}\int_{S_r^+}u^2 .
\end{equation}
By even reflection, this is, up to a factor of two, the Weiss functional on the full ball. See Weiss \cite{Weiss} for the obstacle problem and Garofalo and Petrosyan \cite[Theorem~1.4.1 and Remark~1.4.2]{GP} for the one-parameter family in the thin obstacle problem. In our case,
\begin{equation}\label{eq-weiss-der}
 \mathcal W_l'(r)=2r^{-d-2l}\int_{S_r^+}(x\cdot Du-lu)^2 .
\end{equation}

Let us recall the relation with Almgren's frequency. For $u\not\equiv0$, let
\[
 \mathcal H(r)=r^{1-d}\int_{S_r^+}u^2,\qquad
 N(r)=\frac{r\int_{B_r^+}|Du|^2}{\int_{S_r^+}u^2}.
\]
An integration by parts gives $r\mathcal H'=2N\mathcal H$. Hence
\[
 \mathcal W_l=r^{-2l}\mathcal H(N-l),\qquad
 \mathcal W_l'=r^{-2l}\mathcal H\left(N'+\frac{2}{r}(N-l)^2\right).
\]
Thus $N'\ge0$ implies $\mathcal W_l'\ge0$ for every $l\ge0$. Conversely, differentiating with $l$ fixed and then taking $l=N(r)$, we obtain $N'(r)\ge0$.

Let us derive \eqref{eq-weiss-der} in a way which suggests how to deal with the boundary integral. Fix $l\ge0$ and write
\[
 r=|x|,\qquad w=r^{-2(l+\mu)},\qquad q=\frac{l+\mu}{r^2}.
\]
We start with the usual Rellich identity
\[
 \mathcal R=x\frac{|Du|^2}{2}-(x\cdot Du)Du,\qquad
 \diver\mathcal R=\mu |Du|^2 .
\]
Since $D\log w=-2qx$, away from $0$ we have
\[
 w^{-1}\diver(w\mathcal R)=-l|Du|^2+2q(x\cdot Du)^2 .
\]
How can we get rid of the first term? Since $\diver(uDu)=|Du|^2$, we add $luDu$ to $\mathcal R$. This gives
\[
 w^{-1}\diver\big(w(\mathcal R+luDu)\big)
 =2q(x\cdot Du)(x\cdot Du-lu).
\]
Now $\diver(wqx)=-2lqw$. Hence to complete the square it suffices to subtract $qlxu^2$. That is, for
\begin{equation}\label{eq-flat}
 J=x\left(\frac{|Du|^2}{2}-qlu^2\right)-(x\cdot Du-lu)Du ,
\end{equation}
we have
\begin{equation}\label{eq-model}
 w^{-1}\diver(wJ)=\diver J-2qx\cdot J=2q(x\cdot Du-lu)^2 .
\end{equation}
On the other hand, integrating $\diver\mathcal R$ and $\diver(uDu)$ over $B_r^+$ gives
\[
 \int_{S_r^+}(\mathcal R+luDu)\cdot\frac{x}{r}
 =(l+\mu)\int_{B_r^+}|Du|^2 .
\]
It follows that
\begin{equation}\label{eq-model-2}
 \frac{1}{l+\mu}\int_{S_r^+}J\cdot\frac{x}{r}
 =\int_{B_r^+}|Du|^2-\frac lr\int_{S_r^+}u^2
 =r^{2(l+\mu)}\mathcal W_l(r).
\end{equation}
Since $J\cdot n=0$ on the plane away from $0$, integrating \eqref{eq-model} with weight $w$ over a half annulus gives \eqref{eq-weiss-der}.

For {\rm(SUCP)}, all we need from \eqref{eq-weiss-der} is that $\mathcal W_l'\ge0$ for large $l$ on a common interval of radii. Indeed, suppose $u\not\equiv0$. Fix $R\in(0,1)$ and then choose $l>N(R)$. Since $\mathcal W_l(R)<0$, by \eqref{eq-weiss} and monotonicity,
\[
 -lr^{-2l}\mathcal H(r)
 \le \mathcal W_l(r)
 \le \mathcal W_l(R)<0,\qquad 0<r<R.
\]
Thus $\mathcal H(r)\ge cr^{2l}$ for $c = - \mathcal W_l(R)/l > 0$, which proves {\rm(SUCP)}.

\subsection{The choice of the center for the Dirichlet problem}
Fix a center $a$ and $l\ge0$. In \eqref{eq-flat} replace $x$ by $X=x-a$ and take $r=|X|$ in $q$ and $w$. The divergence in \eqref{eq-model} is still nonnegative. Integrating over the part of an annulus in $\Om$, we find that for almost every pair of radii the contribution of $\p\Om$ to the difference of the two fluxes is
\[
 -\int_{\p\Om\cap (B_{r_2}(a)\setminus\overline B_{r_1}(a))}
      \frac{w}{l+\mu}J\cdot n,\qquad r_1<r_2 .
\]
Writing $u_n=Du\cdot n$ and $D_{\tan}u=Du-u_n n$, we have
\begin{equation}\label{eq-general-boundary}
 J\cdot n=(X\cdot n)\left(\frac{|D_{\tan}u|^2-u_n^2}{2}-qlu^2\right)
              -(X\cdot D_{\tan}u-lu)u_n .
\end{equation}

Notice that even for $l=0$, the flux need no longer agree with the normalized Dirichlet energy, since the integration of $\diver\mathcal R$ in \eqref{eq-model-2} also gives a boundary term.

For the Dirichlet problem, $u=D_{\tan}u=0$ on $\p\Om$. Thus for every $l\ge0$,
\begin{equation}\label{eq-dir}
 J\cdot n=-\tfrac12(X\cdot n)|\p u/\p n|^2 .
\end{equation}
To have $J\cdot n\le0$, it suffices that
\begin{equation}\label{eq-star}
 (x-a)\cdot n(x)\ge0 .
\end{equation}
For a convex domain this holds for every $a\in\overline\Om$. See Adolfsson, Escauriaza and Kenig \cite[p.~519]{AEK}.

Locally, we can arrange \eqref{eq-star} by moving $a$ a little towards the interior. Indeed, near a $C^1$ boundary point, say $0$, the distance from $0$ to the tangent plane at $x$ is $o(|x|)$. Thus on $\p\Om\cap B_r$ it suffices to move the center a distance $o(r)$ along the inward normal at $0$.

Kukavica and Nystr\"om \cite[Lemmas~3.1 and~3.2]{KN} used such a choice of center for a three-ball inequality on $C^{1,\rm Dini}$ domains. See also Tolsa \cite[Lemma~2.2 and Remark~3.3]{Tol} for centers near Whitney cubes. One can move the center continuously with $r$ by the change of variables $x=y+\psi(|y|)e_d$ of Adolfsson and Escauriaza \cite{AE}. It takes $\p B_r$ to $\p B_r(\psi(r)e_d)$. See also Kenig and Zhao \cite[(4.1)]{KZ} and Felli and Ferrero \cite[(21) in the arXiv version]{FF}.

\subsection{Two centers for the Neumann problem}\label{subsec-neumann}
For the Neumann problem, $u_n=0$ and \eqref{eq-general-boundary} becomes
\begin{equation}\label{eq-neuflux}
 J\cdot n=(X\cdot n)\left(\frac{|D_{\tan}u|^2}{2}
                              -\frac{l(l+\mu)}{|X|^2}u^2\right).
\end{equation}
For a cone with vertex $a$ this vanishes at every regular boundary point away from $a$. When $l=0$, it suffices to move the center in the opposite direction to that in the Dirichlet problem so that $X\cdot n\le0$. For $l>0$, however, the two coefficients have opposite signs wherever $X\cdot n\ne0$.

Since the sign of the coefficient of $|D_{\tan}u|^2$ changes as the center crosses the tangent plane, it is natural to average two fields with centers on opposite sides of the plane.

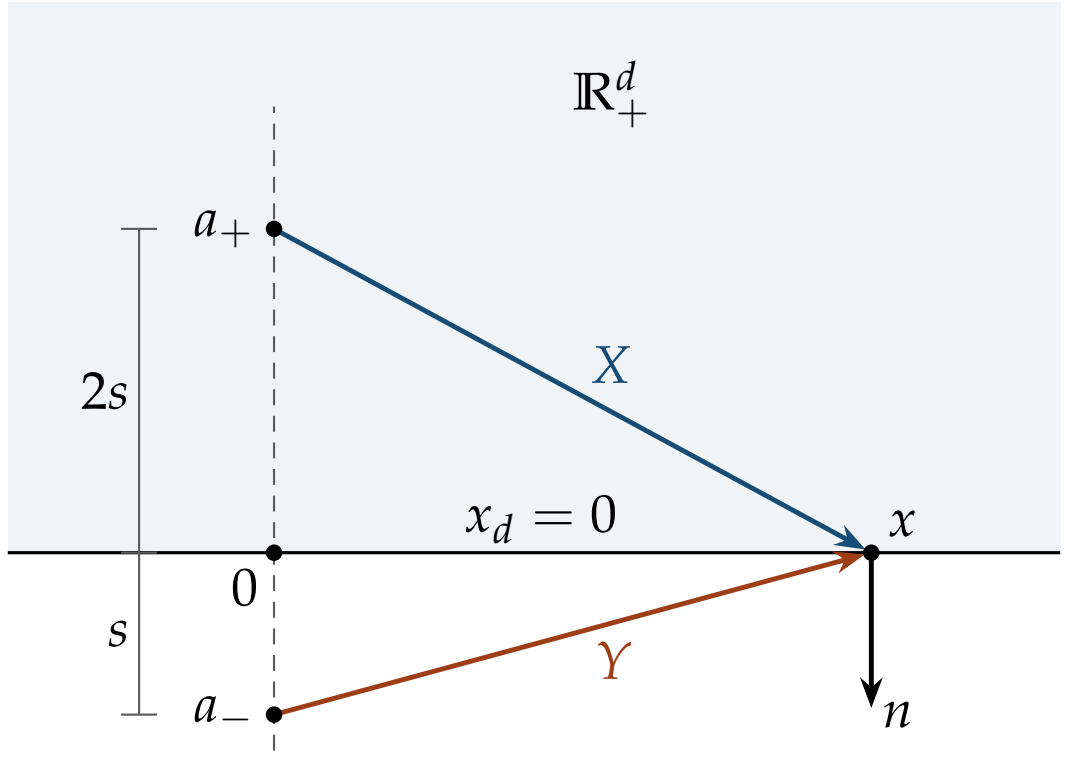
\begin{figure}[htbp]
\centering
\begin{tikzpicture}[x=1.19cm,y=1.19cm,font=\small,
  every node/.style={inner sep=1.6pt},
  field/.style={line width=.92pt,-{Stealth[length=5.7pt,width=4.2pt]},shorten >=1.25pt},
  guide/.style={black!65,thin,densely dashed},
  point/.style={circle,inner sep=0pt,minimum size=3.1pt,fill=black}]
\definecolor{xcolorfield}{RGB}{23,76,118}
\definecolor{ycolorfield}{RGB}{157,62,22}
\definecolor{domaincolor}{RGB}{240,244,246}
\begin{scope}
  \fill[domaincolor] (-1.48,0) rectangle (4.37,3.06);
  \draw[semithick] (-1.48,0)--(4.37,0);
  \draw[guide] (0,-1.1)--(0,2.48);
  \coordinate (A) at (0,1.8);
  \coordinate (B) at (0,-.9);
  \coordinate (P) at (3.32,0);
  \draw[field,xcolorfield] (A)--(P) node[pos=.51,above right] {$X$};
  \draw[field,ycolorfield] (B)--(P) node[pos=.52,below right] {$Y$};
  \node[point,label=left:$a_+$] at (A) {};
  \node[point,label=left:$a_-$] at (B) {};
  \node[point,label=below left:$0$] at (0,0) {};
  \node[point,label=above right:$x$] at (P) {};
  \node at (1.88,2.55) {$\Rdp$};
  \draw[field] (P)--(3.32,-.90) node[right] {$n$};
  \draw[thin,black!65] (-.85,1.8)--(-.65,1.8) (-.85,0)--(-.65,0) (-.85,-.9)--(-.65,-.9);
  \draw[thin,black!65] (-.75,1.8)--(-.75,0) node[midway,left,text=black] {$2s$};
  \draw[thin,black!65] (-.75,0)--(-.75,-.9) node[midway,left,text=black] {$s$};
  \node[above] at (1.48,0) {$x_d=0$};
\end{scope}
\end{tikzpicture}
\caption{At $x$ on the plane, $X\cdot n=2s$ and $Y\cdot n=-s$.}\label{fig-centers}
\end{figure}

Let us first look at \eqref{eq-neuflux} on the plane, keeping the centers fixed. Take $a_+=2se_d$ and $a_-=-se_d$, $s>0$, as in Figure~\ref{fig-centers}. Write $X=x-a_+$ and $Y=x-a_-$.

On the plane $X\cdot n=2s$ and $Y\cdot n=-s$. Thus the terms involving $|D_{\tan}u|^2$ cancel in the normal component of $J_l(X)+2J_l(Y)$, where we write
\[
 J_l(V)=V\left(\frac{|Du|^2}{2}-\frac{l(l+\mu)}{|V|^2}u^2\right)
              -(V\cdot Du-lu)Du .
\]
However, the coefficient of $u^2$ has the wrong sign since $|X|>|Y|$. Moreover, the two weights $|X|^{-2(l+\mu)}$ and $|Y|^{-2(l+\mu)}$ are different on the plane. Even when $s/|X|$ is small, their ratio need not be close to one for large $l$.

Both difficulties suggest the same modification. Put
\begin{equation}\label{eq-matched-flat}
 R_1^2=|X|^2,\qquad R_2^2=|Y|^2+3s^2=R_1^2+6sx_d .
\end{equation}
Then $R_1=R_2$ on the plane and $R_1\le R_2$ in the upper half space. To see which vector field goes with the weight $R_i^{-2(l+\mu)}$, recall that the calculation in \eqref{eq-model} uses $D\log |X|=X/|X|^2$. Thus we take
\[
 \frac{X_i}{|X_i|^2}=D\log R_i,\qquad\text{i.e.,}\qquad
 X_1=X,\quad X_2=\frac{R_2^2}{|Y|^2}Y.
\]
On the plane write $b=|Y|^2/R_1^2=1-3s^2/R_1^2$. We have $X_2\cdot n=-s/b$ and $|X_2|^2=R_1^2/b$. Hence for any $b<c<1$,
\begin{equation}\label{eq-cancel}
 \big(J_l(X_1)+2cJ_l(X_2)\big)\cdot n
 =s(1-c/b)|Du|^2-2s(1-c)\frac{l(l+\mu)}{R_1^2}u^2 .
\end{equation}
For instance, $c=1-s^2/R_1^2$ makes both coefficients strictly negative when $l>0$. The homogeneity $l$ is the same in the two fields.

For a graph $x_d=f(x')$, we replace $x_d$ in the last expression of \eqref{eq-matched-flat} by $x_d-f(x')$. This preserves the equality of the two radii on the graph. The error from differentiating $f$ is multiplied by $l$ in the logarithmic derivative of the weight. The two Weiss identities control $X_i\cdot Du-lu$ for $i=1,2$. Near the graph a suitable difference of these expressions isolates $D_d u$ up to a multiple of $u$ and small errors. This observation leads to the last term of \eqref{eq-fields}, which will allow us to absorb the error uniformly in $l$.

\section{The monotonicity formula and doubling inequalities}\label{sec-mon}

\subsection{A monotonicity formula for the flux}\label{subsec-flux}
Write $x=(x^{\prime},x_d)$ and suppose that near $0$,
\[
 \Om=\{x_d>f(x')\},\qquad f\in C^{1,\al},\quad 0<\al\le1,\qquad
 f(0)=0,\quad Df(0)=0 .
\]
We use $n$ for the outward unit normal to $\Om$ and regard $Df$ as a vector in $\R^d$ with last component zero. For $x\in\overline\Om$ near $0$, $x\ne0$, put
\begin{equation}\label{eq-scales}
 r=|x|,\quad \gamma=\al/8,\quad \psi=r^\gamma,\quad
 \delta=r^{2\gamma},\quad s=r\delta,\quad H=x_d-f(x').
\end{equation}
As in Section~\ref{subsec-neumann}, set
\begin{equation}\label{eq-radii}
 R_1^2=|x-2se_d|^2,\qquad
 R_2^2=|x+se_d|^2+3s^2-6sf=R_1^2+6sH .
\end{equation}
We make a small radial adjustment to compensate for the motion of the centers. Put
\begin{equation}\label{eq-rho}
 \rho_i=R_i e^{-\psi},\qquad i=1,2 .
\end{equation}
Thus $\rho_1=\rho_2$ on $\p\Om$ and $\rho_1<\rho_2$ in $\Om$. Define
\begin{equation}\label{eq-weights}
 G_1=D\log\rho_1,\quad
 G_2=D\log\rho_2+\frac{3s}{R_2^2}Df,\quad
 X_i=\frac{G_i}{|G_i|^2}.
\end{equation}
In computing $G_2$ one differentiates $\log\rho_2$ with the value of $f(x')$ held fixed. Thus only first derivatives of $f$ occur in $DX_2$.

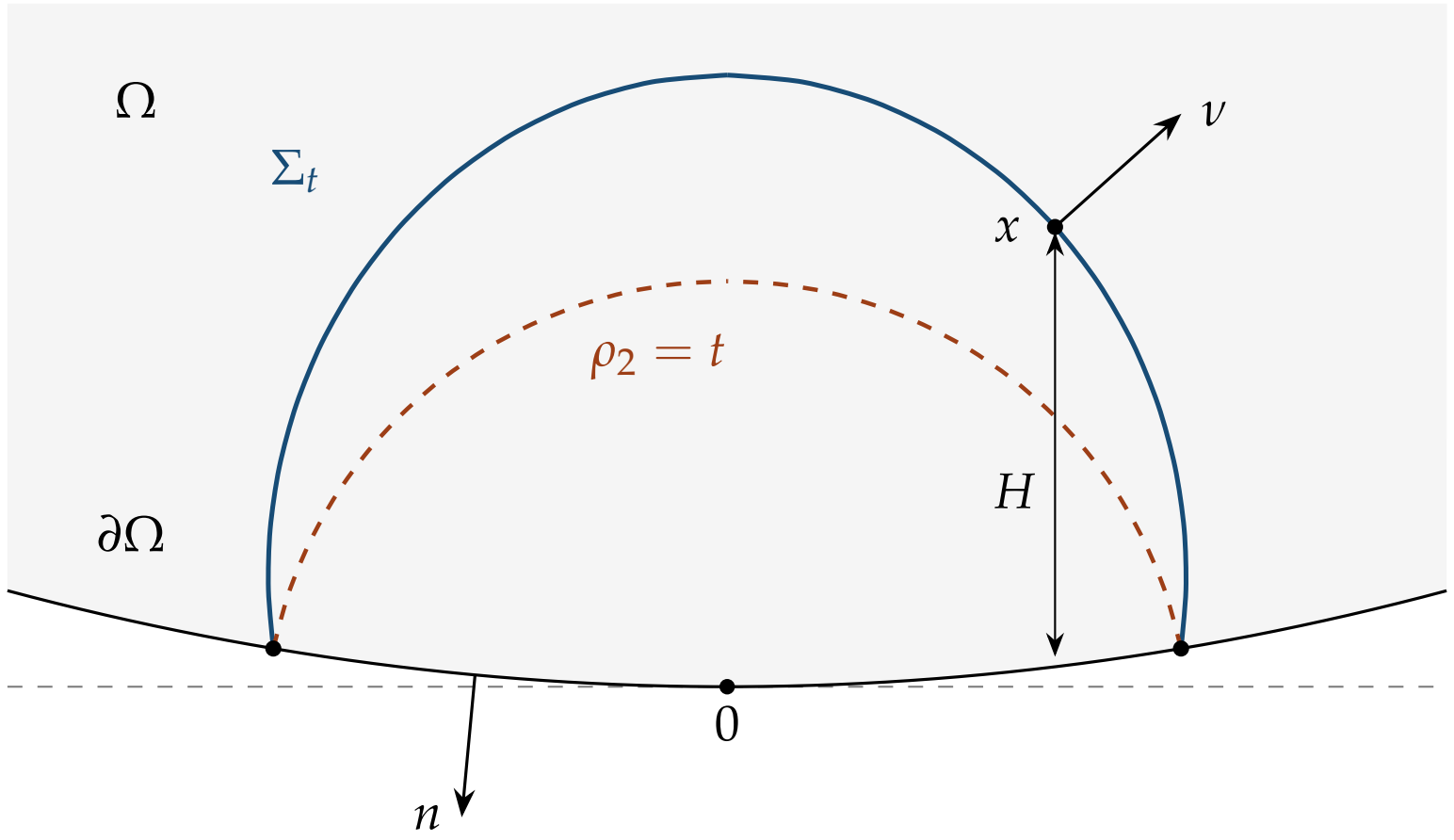
\begin{figure}[htbp]
\centering
\begin{tikzpicture}[scale=3.22,>=Stealth,font=\small]
\definecolor{firstlevel}{RGB}{23,76,118}
\definecolor{secondlevel}{RGB}{157,62,22}
\def\graph{plot[domain=-1.57:1.57,samples=60] (\x,{.085*\x*\x})}
\fill[black!4] \graph -- (1.57,1.49)--(-1.57,1.49)--cycle;
\draw[black!50,thin,dashed](-1.57,0)--(1.57,0);
\draw[semithick]\graph;
\foreach \side in {-1,1}{
 \begin{scope}[xscale=\side]
 \draw[firstlevel,line width=.95pt] plot[smooth] coordinates {
 (.9900,.0833) (1.0007,.2111) (.9969,.3434) (.9770,.4788) (.9399,.6152)
 (.8844,.7502) (.8096,.8806) (.7152,1.0028) (.6014,1.1125)
 (.4697,1.2048) (.3226,1.2751) (.1643,1.3192) (0,1.3342)};
 \draw[secondlevel,dashed,line width=.85pt] plot[smooth] coordinates {
 (.9900,.0833) (.9574,.2019) (.9113,.3139) (.8531,.4180) (.7840,.5132)
 (.7056,.5985) (.6191,.6734) (.5259,.7374) (.4271,.7901)
 (.3241,.8313) (.2178,.8609) (.1094,.8786) (0,.8846)};
 \fill (.99,.0833) circle(.50pt);
 \end{scope}
}
\fill (0,0) circle(.48pt) node[below]{$0$};
\node[firstlevel] at (-.94,1.125) {$\Sigma_t$};
\node[secondlevel] at (-.15,.72) {$\rho_2=t$};
\node at (-1.29,1.28) {$\Om$};
\node at (-1.30,.335) {$\p\Om$};
\draw[->,semithick] (-.55,.0257)--(-.579,-.285) node[left]{$n$};
\fill (.7152,1.0028) circle(.50pt) node[left,xshift=-3pt,yshift=-.5pt]{$x$};
\draw[->,semithick] (.7152,1.0028)--(.991,1.250) node[right]{$\nu$};
\draw[<->,thin,shorten >=1pt,shorten <=2pt](.7152,.0435)--(.7152,1.0028)
  node[left,pos=.40]{$H$};
\end{tikzpicture}
\caption{The level surfaces $\rho_1=t$ and $\rho_2=t$ meet on the graph. Both fields in \eqref{eq-flux} are integrated over $\Sigma_t=\Om\cap\{\rho_1=t\}$.}\label{fig-moving}
\end{figure}

Fix $l>0$, write $\mu=(d-2)/2$, $\tau=l+\mu$, and let $\ep>0$ be a small constant. With $J_l$ as in Section~\ref{subsec-neumann}, put
\begin{equation}\label{eq-fields}
 \begin{aligned}
 F_1&=J_l(X_1),\\
 F_2&=2(1-\delta^2)J_l(X_2)
          +\ep l\delta^3u\left(\delta Du-\frac{lu}{r}e_d\right).
 \end{aligned}
\end{equation}
For $t>0$ small, let
\[
 U_t=\Om\cap\{\rho_1<t\},\qquad
 \Sigma_t=\Om\cap\{\rho_1=t\},\qquad
 \nu=D\rho_1/|D\rho_1|.
\]
All the sets are taken in the coordinate neighborhood of $0$. Since $\rho_1/r=1+O(\psi)$ and $D\rho_1=x/r+O(\psi)$, these surfaces are radial graphs. We integrate both fields on the same surface $\Sigma_t$ (see Figure~\ref{fig-moving}). Define
\begin{equation}\label{eq-flux}
 \mathcal W_l(t)=\frac{1}{3\tau}
 \int_{\Sigma_t}r^{2-d}\left(\frac{F_1}{\rho_1^{2l}}
                       +\frac{F_2}{\rho_2^{2l}}\right)\cdot\nu\,dS .
\end{equation}
Setting $\psi=\delta=0$ in the definitions gives \eqref{eq-weiss} in the half space by \eqref{eq-model-2}.

\begin{proposition}[Monotonicity formula]\label{prop-flux}
Fix $\ep>0$ sufficiently small depending only on $d$. There exist $t_*>0$ and $l_0\ge1$ depending only on $d,\al,\ep$ and the $C^{1,\al}$ character of the graph such that, for every weak solution $u\in H^1(\Om\cap B_1)$ of \eqref{eq-problem} and every constant $l\ge l_0$,
\begin{equation}\label{eq-mon}
 \mathcal W_l'(t)\ge0\qquad \text{in }(0,t_*)
\end{equation}
in the distributional sense.
\end{proposition}

\begin{proof}[Proof of {\rm(SUCP)} assuming Proposition~\ref{prop-flux}]
Take the boundary point to be $0$ and $n(0)=-e_d$. Suppose $u$ vanishes to infinite order there. Recall that testing \eqref{eq-problem} with $u$ times the square of a cutoff gives
\begin{equation}\label{eq-cacc}
 \int_{\Om\cap B_a(y)}|Du|^2\le\frac{C}{(b-a)^2}m_y(b),
 \qquad 0<a<b,\quad B_b(y)\subseteq B_1 .
\end{equation}
For each fixed $l$, the flux is continuous in $t$ by transversality and boundary $C^1$ regularity, as detailed below. Since $r\approx t$ and $\rho_2\ge\rho_1=t$ on $\Sigma_t$, coarea and \eqref{eq-cacc} give
\[
 \int_a^{2a}|\mathcal W_l(t)|\,dt
 \le C_l a^{1-d-2l}m_0(4a)=o(a).
\]
Thus $\mathcal W_l$ tends to zero along a sequence approaching $0$, and \eqref{eq-mon} gives $\mathcal W_l(t)\ge0$.

Now fix $t$. Since $X_i=x+O(r\psi)$ and $\nu=x/r+O(\psi)$, for $i=1,2$ we have
\[
 F_i\cdot\nu\le Cr|Du|^2-c\,l^2u^2/r
\]
by Young's inequality. Using $\rho_2^{-2l}\le t^{-2l}$ for the positive term and retaining just the negative term from $F_1$, we obtain
\[
 l^2\int_{\Sigma_t}u^2\le Ct^2\int_{\Sigma_t}|Du|^2 .
\]
Neither $C$ nor $\Sigma_t$ depends on $l$. Letting $l\to\infty$ and varying $t$ gives $u=0$ near $0$. The conclusion follows by interior unique continuation.
\end{proof}

\subsection{Proof of Proposition~\ref{prop-flux}}
\begin{proof}
Write
\[
 \theta=x/r,\quad p=Du,\quad v=lu/r,\quad E=|p|^2+v^2,\quad
 w_i=r^{-2\mu}\rho_i^{-2l},\quad \cF=w_1F_1+w_2F_2 .
\]
We shall prove
\begin{equation}\label{eq-positive}
 \cF\cdot n\le0\quad\text{on }\p\Om,\qquad
 \diver\cF\ge c\psi w_1 E\quad\text{in }\Om
\end{equation}
in a punctured neighborhood of $0$, uniformly for $l\ge l_0$. Indeed, integrating over $U_t\setminus\overline U_a$ gives $3\tau(\mathcal W_l(t)-\mathcal W_l(a))\ge0$ for $0<a<t<t_*$. After flattening the graph, the boundary $C^1$ estimate for the conormal problem gives continuity of $Du$ up to the boundary. Thus the normal derivative vanishes there by the weak equation. One may first integrate above $x_d=f(x')+\eta$ and let $\eta\downarrow0$, since the second derivatives of $u$ cancel in the divergence. The transversality at the edge follows from the calculation below.

\smallskip
\noindent\emph{Step 1. The boundary sign.}
Put
\[
 Z_i=rG_i,\quad m_i=|Z_i|^2,\quad Q_i=X_i\cdot p/r-v,
 \qquad X_i=rZ_i/m_i .
\]
All error bounds below are uniform in $l\ge1$, and $o(1)$ refers to $r\downarrow0$. We have
\begin{equation}\label{eq-zdiff}
 Z_2-Z_1=\frac{3rs}{R_2^2}\left(e_d+H D\log\frac{s}{R_1^2}\right),
 \qquad |Df|+|f|/r\le C\delta^4 .
\end{equation}
On the graph let $a=R_1^2/r^2=1+O(\delta^2)$. Differentiating $R_1^2$ gives
\[
 Z_1=A\theta-2\delta e_d/a,\qquad
 Z_2=A\theta+\delta e_d/a,\qquad A=1-\gamma\psi+O(\delta^2).
\]
Since $\theta_d=O(\delta^4)$ and $\theta\cdot n=O(\delta^4)$ there,
\[
 m_1-m_2=(3+o(1))\delta^2,\quad
 Z_1\cdot n/|n_d|=2\delta/a+O(\delta^4),\quad
 Z_2\cdot n/|n_d|=-\delta/a+O(\delta^4).
\]
In particular $\nu\cdot n>0$ at the edge. By the Neumann condition,
\[
 r^{-1}J_l(X_i)\cdot n
 =(Z_i\cdot n)\left(\frac{|p|^2}{2m_i}-\frac{\tau}{l}v^2\right).
\]
Since $w_1=w_2$ on the graph, it follows that
\begin{equation}\label{eq-boundary}
 \frac{\cF\cdot n}{rw_1|n_d|}
 =-\delta^3\left((2+o(1))|p|^2+
        (2\tau/l-\ep+o(1))v^2\right).
\end{equation}

\smallskip
\noindent\emph{Step 2. The two Weiss identities.}
For a nonvanishing $C^1$ field $V$ put $q=\tau/|V|^2$ and $P=|p|^2/2-qlu^2$. The calculation of \eqref{eq-model} with $x$ replaced by $V$ gives
\begin{equation}\label{eq-rellich-new}
 \begin{aligned}
 \diver J_l(V)-2qV\cdot J_l(V)
 ={}&2q(V\cdot p-lu)^2\\
 &+(\diver V-2\mu)P-p\cdot(DV)p-lu^2 V\cdot Dq .
 \end{aligned}
\end{equation}
Indeed the Hessian terms cancel by harmonicity, and $q|V|^2=l+\mu$. We claim that
\begin{equation}\label{eq-radial}
 w_i^{-1}\diver(w_iJ_l(X_i))
 \ge \tau m_i Q_i^2+c\psi E-C\delta E
 -C\mathbf1_{\{i=2\}}l\delta |Df|E .
\end{equation}

To verify this, put $b=(1-\gamma\psi)^{-1}$. The definitions give
\begin{equation}\label{eq-DX}
 Z_i=b^{-1}\theta+O(\delta),\qquad
 DX_i=b\Id+rb'\theta\otimes\theta+O(\delta),\qquad
 rb'=\gamma^2\psi b^2 .
\end{equation}
In fact $r|D(Z_i-b^{-1}\theta)|\le C\delta$ by \eqref{eq-zdiff} and $|s'|+r|s''|\le C\delta$. Take $V=X_i$ in \eqref{eq-rellich-new}. Then $q=\tau m_i/r^2$ and
\[
 V\cdot Dq=-2q\frac{V\cdot(DV)V}{|V|^2}
           =-2q(b+rb'+O(\delta)).
\]
Consequently the second line of \eqref{eq-rellich-new} equals
\[
 2\mu(b-1)P+rb'\left(\frac{|p|^2}{2}-(p\cdot\theta)^2
                    +\frac{\tau}{l}m_i v^2\right)+O(\delta E).
\]
On the other hand,
\[
 D\log w_i+2qV=\frac{2\mu}{r}(Z_i-\theta)
                  +\mathbf1_{\{i=2\}}\frac{6ls}{R_2^2}Df .
\]
Since $Z_i-\theta=(1-b)Z_i+O(\delta)$ and $Z_i\cdot V=r$, the first term, dotted with $J_l(V)=VP-rQ_i p$, cancels $2\mu(b-1)P$ up to $O(\delta E+\psi|Q_i||p|)$. Finally,
\[
 p\cdot\theta=b^{-1}(Q_i+v)+O(\delta|p|),\qquad
 m_i=b^{-2}+O(\delta).
\]
Hence the parenthesis multiplying $rb'$ is bounded below by $cE-CQ_i^2$. Young's inequality and $\psi^2=\delta$ give \eqref{eq-radial}, after decreasing the radius.

\smallskip
\noindent\emph{Step 3. The error from the graph.}
The last term in \eqref{eq-radial} is $O(l\delta^5 E)$. For fixed $r$ it cannot be absorbed by $\psi E$ for all $l$. We show how the last term of \eqref{eq-fields} gives a gain of order $l\delta^4 E$ with weight $w_2$.

Write $C_*=r\delta^3v(\delta p-ve_d)$. Differentiating, using $\Delta u=0$ and $rD\log w_2=-2lZ_2+O(1+l\delta^5)$, gives
\begin{equation}\label{eq-correction}
 \begin{aligned}
 w_2^{-1}\diver(w_2 C_*)
 ={}&l\delta^4\big(|p|^2-2vZ_2\cdot p\big)
      +2l\delta^3 v\big((Z_2)_dv-p_d\big)\\
 &+O\big((\delta^3+l\delta^8)E\big).
 \end{aligned}
\end{equation}
To estimate the second term use
\begin{equation}\label{eq-diffQ}
 m_2Q_2-m_1Q_1=(Z_2-Z_1)\cdot\big(p-(Z_1+Z_2)v\big).
\end{equation}
By \eqref{eq-zdiff}, $Z_2-Z_1=(3rs/R_2^2)(e_d+O(H/r))$ and
$-(Z_1)_d=(2+o(1))\delta+O(H/r)$. It follows that
\[
 v\big((Z_2)_dv-p_d\big)
 \ge (2-o(1))\delta v^2
 -\frac{R_2^2}{3rs}v(m_2Q_2-m_1Q_1)-C(H/r)E.
\]
Using $|p|^2-2vZ_2\cdot p\ge |p|^2/2-2m_2v^2$ and $m_2=1+o(1)$ in \eqref{eq-correction}, we obtain
\begin{align*}
 w_2^{-1}\diver(w_2 C_*)\ge{}&
 c l\delta^4 E-C l\delta^2 |v|(|Q_1|+|Q_2|)\\
 &-C\big(\delta^3+l\delta^3 H/r\big)E .
\end{align*}
Here and below we decrease the radius to absorb terms of higher order in $\delta$.

Now $w_2\le w_1$. After multiplication by $\ep w_2$, the mixed terms cost at most half the squares in \eqref{eq-radial} and $C\ep^2 l\delta^4w_2 v^2$. Choose $\ep$ small and then $r$ small, so the remaining gain absorbs $Cl\delta^5w_2E$. The term with $H$ is estimated using
\begin{equation}\label{eq-decay}
 \frac{w_2}{w_1}=\left(1+\frac{6sH}{R_1^2}\right)^{-l},
 \qquad l\delta\,\frac Hr w_2\le Cw_1 .
\end{equation}
Indeed $ly(1+y)^{-l}$ is bounded for $y\ge0$, $l\ge1$. The derivative of $1-\delta^2$ costs $O(\delta^2 w_2E)$. Combining the estimates gives
\[
 \diver\cF\ge (c\psi-C\delta)w_1 E
         +c l(w_1 Q_1^2+w_2Q_2^2)+c\ep l\delta^4 w_2 E .
\]
Since $\delta=o(\psi)$, this proves \eqref{eq-positive}.
\end{proof}

\subsection{Doubling at a boundary point}\label{subsec-mass}
To prove estimate \eqref{eq-doubling} in Theorem \ref{thm}, it suffices to establish a local doubling inequality at each boundary point. 

\begin{proposition}\label{prop-mass}
Under the assumptions of Theorem~\ref{thm}, suppose $n(0)=-e_d$. There exist $C,R_0>0$, depending only on $d,\al$ and the $C^{1,\al}$ character of the graph, such that
\begin{equation}\label{eq-local-doubling}
 \sup_{0<r\le R}N_u(0,r)\le C(1+N_u(0,R)),\qquad 0<R<R_0 .
\end{equation}
\end{proposition}

\begin{proof}
We may assume $u$ is nonconstant. For $U_t,\Sigma_t$ as in Section~\ref{subsec-flux}, write
\[
 D(t)=\int_{U_t}|Du|^2,\quad
 \mathcal H(t)=\int_{\Sigma_t}u^2,\quad
 N(t)=\frac{tD(t)}{\mathcal H(t)},\quad
 B(t)=\int_{\Sigma_t}|Du|^2 .
\]
Here $\mathcal H$ denotes the unnormalized height. We have $D=\int_{\Sigma_t}u u_\nu$ and $\mathcal H>0$ by Green's formula and interior analyticity. Our aim is to compare the sign of $\mathcal W_l$ with that of $N-l$. The ratio $w_2/w_1$ in \eqref{eq-decay} need not be close to one on $\Sigma_t$, even for small $t$. We overcome this difficulty by making the comparison only where $N'\le0$.

\smallskip
\noindent\emph{Step 1. Approximate homogeneity where $N'\le0$.}
We claim that at each such radius,
\begin{equation}\label{eq-descending}
 t^2 B\le C(N+1)^2\mathcal H,\qquad
 \int_{\Sigma_t}(t u_\nu-Nu)^2\le C\psi(t)(N+1)^2\mathcal H .
\end{equation}
In this proof $\psi(t)=t^\gamma$, $\delta(t)=t^{2\gamma}$. On $\Sigma_t$ we have
\[
 r/t=1+O(\psi(t)),\quad |D\rho_1|=1+O(\psi(t)),\quad
 \nu=\theta+O(\psi(t)),\quad t\diver\nu=d-1+O(\psi(t)).
\]
These follow by differentiating \eqref{eq-radii}--\eqref{eq-weights}. The Rellich identity with the constant vector field $e_d$ gives
$\int_{\p\Om\cap\{\rho_1<t\}}|Du|^2\le CB$ since $n_d\le-1/2$ and $u_n=0$. Applying the identity with $x$, and using $|x\cdot n|\le Cr^{1+\al}$ on the graph, gives
\begin{equation}\label{eq-B}
 t\left(\frac B2-\int_{\Sigma_t}u_\nu^2\right)
 =\mu D+O(\psi(t)tB).
\end{equation}
By coarea, $D'=(1+O(\psi(t)))B$. Integrating $\diver(u^2\nu)$ between two level surfaces yields
\begin{align}
 \mathcal H'
 &=\int_{\Sigma_t}\frac{u^2\diver\nu+2u u_\nu}{|D\rho_1|}
 -\int_{\p\Om\cap\{\rho_1=t\}}\frac{\nu\cdot n}{|D_{\tan}\rho_1|}u^2\notag\\
 &\le \frac{d-1+C\psi(t)}t\mathcal H+2D+C\psi(t)\sqrt{\mathcal H B}.
 \label{eq-height}
\end{align}
Here we used $\nu\cdot n>0$ at the edge. Transversality and continuity of $u,Du$ imply that $D,\mathcal H$ are continuously differentiable.

At $N'\le0$, we have $t^2D'\le N(t\mathcal H'-\mathcal H)$. Substituting \eqref{eq-height} and using Young's inequality gives
\[
 t^2B\le\big(2N^2+2\mu N+C\psi(t)(N+1)^2\big)\mathcal H .
\]
Together with \eqref{eq-B} this gives \eqref{eq-descending}, since the integral on its left in the second estimate equals $t^2\int_{\Sigma_t}u_\nu^2-N^2\mathcal H$.

\smallskip
\noindent\emph{Step 2. Comparison with the flux.}
Write
\[
 a=1+2(1-\delta^2)(R_1/R_2)^{2l},\qquad
 \mathcal H_a(t)=\int_{\Sigma_t}a u^2 .
\]
For $l\ge l_0$, $l/2\le N(t)\le2l$ and $N'(t)\le0$, we claim that
\begin{equation}\label{eq-compare-flux}
 \frac{3t^{2\tau+1}\mathcal W_l(t)}{\mathcal H_a(t)}
 =N(t)-l+O(\sqrt{\psi(t)}\,l).
\end{equation}
Indeed $1\le a\le3$, so \eqref{eq-descending} gives
\begin{equation}\label{eq-weighted-moment}
 t\int_{\Sigma_t}a u u_\nu
 =N\mathcal H_a+O(\sqrt{\psi(t)}\,l\mathcal H)
\end{equation}
by Cauchy's inequality. This estimate uses only the boundedness of the weight.

For the gradient terms we also use
\[
 |a-3|+r|Da|\le Cl\delta(r).
\]
This follows from $0\le\log(R_2/R_1)\le C\delta$ and $r|D\log(R_2/R_1)|\le C\delta$. Integrating the divergence of $a(x)(x|Du|^2/2-(x\cdot Du)Du)$ as in \eqref{eq-B}, we obtain
\begin{align*}
 t\int_{\Sigma_t}a\left(|Du|^2/2-u_\nu^2\right)
 &=\mu\int_{U_t}a|Du|^2+O(l\delta(t)D+\psi(t)tB)\\
 &=\mu N\mathcal H_a/t+O(\psi(t)l^2\mathcal H/t).
\end{align*}
In the last step we used $|a-\mathcal H_a/\mathcal H|\le Cl\delta(t)$ in $U_t$ and \eqref{eq-descending}.

Finally $X_i=x+O(r\psi)$ and the correction in \eqref{eq-fields} is $O(r\delta^3 E)$. Expanding \eqref{eq-flux} gives
\begin{align*}
 3\tau t^{2\tau}\mathcal W_l(t)
 ={}&t\int_{\Sigma_t}a\left(|Du|^2/2-u_\nu^2\right)
       +l\int_{\Sigma_t}a u u_\nu-\frac{l\tau}t\mathcal H_a\\
 &+O\big(\psi(t)(tB+l^2\mathcal H/t)\big).
\end{align*}
The preceding estimates and \eqref{eq-weighted-moment} prove \eqref{eq-compare-flux}.

\smallskip
\noindent\emph{Step 3. Comparing frequencies at two radii.}
We have, for $0<b<t$ sufficiently small,
\begin{equation}\label{eq-N-moving}
 N(b)\le(1+C\sqrt{\psi(t)})\max\{N(t),l_0\}.
\end{equation}
Indeed, take $\eta=C_0\sqrt{\psi(t)}<1/4$ and $l=\max\{N(t),l_0\}/(1-\eta)$. If $N(b)>(1+\eta)l$, there are $b<t_1<t_2\le t$ with
\[
 N(t_1)=(1+\eta)l,\qquad N(t_2)=(1-\eta)l,\qquad N'(t_i)\le0 .
\]
Take the first crossing of each value. For $C_0$ large, \eqref{eq-compare-flux} implies $\mathcal W_l(t_1)>0>\mathcal W_l(t_2)$, contrary to \eqref{eq-mon}.

\smallskip
\noindent\emph{Step 4. Doubling on ordinary balls.}
Fix $R$ small. On $I=[3R/5,4R/5]$ we have $\Om\cap B_{R/2}\subset U_t\subset B_{9R/10}$. We first find $t_0\in I$ such that
\[
 N(t_0)\le C(1+N_u(0,R)).
\]
It suffices to consider the case $N\ge1$ on $I$. By Cauchy's inequality, $D^2\le\mathcal H B\le C\mathcal H D'$, so $D'/D\ge cN/t$. Also
\[
 \int_{U_t}u^2\le C(t\mathcal H+t^2D).
\]
To see this, integrate $\diver((x+t e_d)u^2)$ on $U_t$, using $(x+t e_d)\cdot n\le0$ on the graph, and apply Young's inequality. Hence $m_0(R/2)\le CR^2D(3R/5)$. By \eqref{eq-cacc}, $R^2D(4R/5)\le Cm_0(R)$. Integrating $D'/D\ge cN/t$ over $I$ gives the desired radius.

By \eqref{eq-N-moving}, $N(t)\le K=C(1+N_u(0,R))$ for $t\le t_0$, with $K\ge1$. To handle the last term of \eqref{eq-height}, set
\[
 P(t)=\mathcal H(t)-\frac{tD(t)}{2K},\qquad
 \mathcal H/2\le P\le\mathcal H .
\]
Using $D\le\sqrt{\mathcal H B}$ and $B\le CD'$, we obtain
\[
 P'\le\frac Ct\mathcal H+C\sqrt{\mathcal H D'}-\frac{t}{2K}D'
      \le\frac{CK}tP .
\]
It follows that $\mathcal H(t)\le2(t/b)^{CK}\mathcal H(b)$ for $0<b<t\le t_0$. For $r\le R/2$, coarea now gives
\[
 m_0(r)\le C\int_0^{11r/10}\mathcal H(t)\,dt
 \le e^{CK}\int_0^{11r/30}\mathcal H(t)\,dt
 \le e^{CK}m_0(r/2).
\]
Here $9/10<\rho_1/|x|<11/10$ in the neighborhood under consideration. For $R/2<r\le R$, use $m_0(r)/m_0(r/2)\le m_0(R)/m_0(R/4)$. This proves \eqref{eq-local-doubling}.
\end{proof}

\section{Asymptotic expansion at a point of finite vanishing order}\label{sec-limit}

\begin{proposition}\label{prop-exp}
Let $\Om$ be $C^{1,\rm Dini}$ near $0$ with $n(0)=-e_d$. Suppose $u\in H^1(\Om\cap B_1)$ solves \eqref{eq-problem} and does not vanish to infinite order at $0$. Then the conclusion of Corollary~\ref{cor-exp} holds at $0$.
\end{proposition}

\begin{proof}
Write $\Om$ near $0$ as $\{x_d>f(x')\}$, where $f(0)=0$ and $Df(0)=0$. Let $v(y)=u(y',y_d+f(y'))$. Then after flattening, in a half ball centered at $0$,
\[
 \diver(BDv)=0,\qquad BDv\cdot e_d=0\quad\text{on }y_d=0,\qquad
 B=\begin{pmatrix}
 \Id_{d-1}&-Df\\
 -(Df)^t&1+|Df|^2
 \end{pmatrix}.
\]
In particular, $B(0)=\Id$ and $\|B-\Id\|_{L^\infty(B_r^+)}\le C\omega(r)$, where $\omega$ is a Dini modulus of $Df$.

\smallskip
\noindent\emph{Step 1. The limiting homogeneity.}
Write
\[
 H(r)=\left(r^{-d}\int_{B_r^+}v^2\right)^{1/2},\qquad
 v_r(y)=\frac{v(ry)}{H(r)} .
\]
Since $B$ is continuous at $0$ with $B(0)=\Id$, \cite[Lemma~3.1]{Li} gives
\[
 \lim_{r\downarrow0} \frac{H(2r)}{H(r)}=2^k
\]
for some integer $k\ge0$. Indeed, otherwise $v$ vanishes at an infinite order, and hence for $u$ by the bi-Lipschitz change of variables, a contradiction.

We need to strengthen the convergence in \cite[Corollary~3.2]{Li} to $C^1$ up to the plane. Since $H(8r)\le CH(r)$, the $v_r$ are bounded in $L^2(B_8^+)$ and hence in $H^1(B_4^+)$ by Caccioppoli's inequality. Since $|B(ry)-B(rz)|\le C\omega(r|y-z|)\le C\omega(|y-z|)$, the matrices $B(r\,\cdot)$ have a common Dini modulus. The standard boundary $C^1$ estimates for the conormal problem give uniform boundedness and equicontinuity of $Dv_r$ on $\overline{B_1^+}$. Thus by the Arzel\`a--Ascoli theorem, from any sequence $r\downarrow0$ we can extract a subsequence along which
\begin{equation}\label{eq-profile}
 v_r\longrightarrow P\quad\text{in }C^1(\overline{B_1^+}),\qquad \int_{B_1^+}P^2=1 .
\end{equation}
It is easy to see that $P$ is a homogeneous harmonic polynomial of degree $k$, even in $y_d$.

\smallskip
\noindent\emph{Step 2. The spherical harmonic coefficients of degree $k$.}
It remains to show that $r^{-k}v(r\,\cdot)$ has a nonzero limit independent of the subsequence. Let $Y_1,\ldots,Y_m$ be an orthonormal basis in $L^2(S_1^+)$ of the restrictions of homogeneous harmonic polynomials of degree $k$, even in $y_d$. Let
\[
 w_r(y)=r^{-k}v(ry),\qquad a_j(r)=\int_{S_1^+}w_rY_j,\qquad
 a(r)=(a_1(r),\ldots,a_m(r)).
\]
By \eqref{eq-profile}, as $r\downarrow0$,
\begin{equation}\label{eq-anchor}
 |a(r)|=\big(\sqrt{d+2k}+o(1)\big)r^{-k}H(r),\qquad
 \|w_r\|_{C^1(\overline{B_1^+})}\le C|a(r)|.
\end{equation}
Indeed, every limit $P$ in \eqref{eq-profile} belongs to the span of the $Y_j$ and satisfies $\int_{S_1^+}P^2=(d+2k)\int_{B_1^+}P^2=d+2k$.

For $B=\Id$, $a(r)$ is constant by orthogonality of the spherical harmonics of different degrees after even reflection. For variable $B$ we claim that
\begin{equation}\label{eq-moment}
 r|a'(r)|\le C\omega(r)|a(r)|.
\end{equation}
To see this, write $F_r=(\Id-B(r\,\cdot))Dw_r$. On $S_1^+$, with $\nu=y$, we have $r\p_r w_r=\p_\nu w_r-kw_r$ and $\p_\nu Y_j=kY_j$. An integration by parts gives,
\begin{align*}
 r a_j'(r)
 &=\int_{S_1^+}(Y_j\p_\nu w_r-w_r\p_\nu Y_j)\\
 &=\int_{S_1^+}Y_j F_r\cdot\nu-\int_{B_1^+}DY_j\cdot F_r .
\end{align*}
Indeed, both $Dw_r-F_r$ and $DY_j$ are divergence free with zero normal component on the plane. Testing with $Y_j$ and $w_r$, respectively, times a radial cutoff approximating $\mathbf1_{B_1}$ gives
\[
 \int_{S_1^+}\big(Y_j(Dw_r-F_r)-w_rDY_j\big)\cdot\nu
 =-\int_{B_1^+}DY_j\cdot F_r .
\]
Since $\|F_r\|_{L^\infty(B_1^+)}\le C\omega(r)|a(r)|$ by \eqref{eq-anchor}, this proves \eqref{eq-moment}.

From \eqref{eq-moment} and the Dini condition, we have $a(r) \rightarrow a_0 \neq 0$. The desired expansions follows from the $C^1$ convergence proved in Step 1.
\end{proof}

\section*{Declaration on the use of generative AI}

The original proof of Theorem~\ref{thm} was generated by OpenAI's Astra~6.3.

The author had previously attempted to solve this problem by seeking a suitable vector field that would yield a certain ``concavity'' in place of the convexity used in the Dirichlet problem. These attempts were unsuccessful. When the author posed the problem to Astra~6.3 shortly after its release, the model initially proposed an argument based on Carleman estimates. Owing to his unfamiliarity with some of the subtleties involved in the choice of Carleman weights, the author did not feel sufficiently confident in his understanding of the argument. Drawing on his earlier observations, the author then worked with the model to seek a proof based on a monotonicity formula.

The author subsequently worked to simplify the proof and refine the formulation of the monotonicity formula, with further assistance from the model, and added the discussion on the asymptotic expansion. While there may still be room for improvement in its formulation, the author believes that the Weiss-type approach offers a new perspective on the study of unique continuation.

\end{document}